\documentclass[12pt,psfig,reqno]{amsart}

\usepackage{amsfonts}
\usepackage{amscd}
\usepackage{amssymb,amsfonts,latexsym}
\usepackage{graphics,verbatim}
\usepackage{graphicx}
\usepackage{indentfirst}
\usepackage[usenames]{color} 
\usepackage[noadjust]{cite}
\usepackage{hyperref}

\makeatletter

\renewcommand\section{\@startsection {section}{1}{\z@}%
                                   {-3.5ex \@plus -1ex \@minus -.2ex}%
                                   {2.3ex \@plus.2ex}%
                                   {\centering\normalfont\bf}}

 \numberwithin{equation}{section}
\numberwithin{equation}{section}

\numberwithin{equation}{section}

\theoremstyle{plain}
\newtheorem{thm}{Theorem}[section]
\newtheorem{lemma}[thm]{Lemma}
\newtheorem{pro}[thm]{Proposition}
\newtheorem{cor}[thm]{Corollary}
\newtheorem{ex}[thm]{Example}

\newtheorem{re}[thm]{Remark}

\newtheorem{thmx}{Theorem}

\begin{document}

\title{Spectrality of Moran measures with three-element digit sets}

\author{Xin-Han Dong$^1$}
\author{Zhi-Yong Wang$^2$}
\author{Xiao-Yu Yan$^{3\;*}$}
\author{Ming-Shu Yang$^1$}

\date{\today}
\thanks{This work was supported by the NNSF of China (No. 12371072), Hunan Provincial Natural Science Foundation of China (No. 2024JJ4017), Science and
Technology Innovation Program of Hunan Province (No. 2024RC3227) and Guangxi Natural Science Foundation under Grant (No. 2025GXNSFBA069558). \\
$^*$Corresponding author.}
\address{$^1$School of Mathematical Sciences \& Center for Applied Mathematics of Guangxi, Guangxi Minzu University, Nanning, 530006, China;
$^2$College of Mathematics and Computational Science, Hunan First Normal University, Changsha, Hunan 410205, P.R. China;
and $^3$Key Laboratory of Computing and Stochastic Mathematics (Ministry of Education), School of Mathematics and Statistics, Hunan Normal University, Changsha, Hunan 410081, P.R. China.}

\email{xhdong@hunnu.edu.cn\;(X.-H. Dong)}
\email{wzyzzql@163.com\;(Z.-Y. Wang)}
\email{xyyan1103@163.com\;(X.-Y. Yan)}
\email{msyang22@gxmzu.edu.cn\;(M.-S. Yang)}

\maketitle \vskip 0.05in

\begin{abstract}
A fundamental problem in harmonic analysis on fractals is to determine which measures admit a Fourier basis. For Moran measures on $\mathbb R^d$, spectrality criteria
commonly assume that the expanding matrices have integer
entries and that the digit sets are contained in $\mathbb Z^d$. In this paper, we remove these assumptions for one-dimensional Moran measures with three-element digit sets and derive necessary conditions for spectrality. We then establish two sufficient conditions and construct an explicit spectrum. These results substantially extend earlier work in the integer setting. Our method also applies in more general settings, including higher dimensions.
\end{abstract}

\medskip

\tableofcontents
\section {Introduction}

This article is a continuation of \cite{DLWYY}, in which spectrality criteria for infinite convolutions were established. Here we apply  these criteria to a class of Moran measures on $\Bbb R$ with three-element digit sets. More specifically, let $a_n,b_n, p_n\in\Bbb R\setminus\{0\}$ with $|p_n|>1$, and set $P_n=p_n\cdots p_1$ and $D_n=\{0,a_n,b_n\}$.  If the sequence of discrete probability
measures
\begin{align}\label{(1.1)}
\mu_k:=\delta_{P_1^{-1}D_1}*\delta_{P_2^{-1}D_2}*\cdots*
\delta_{P_k^{-1}D_k}
\end{align}
converges weakly to a probability measure, we call its limit the Moran measure associated with the sequence $\{p_n,a_n,b_n\}$,  and write
\begin{align}\label{(1.2)}
\mu_{\{p_n, a_n, b_n\}}=\delta_{P_1^{-1}D_1}\ast\delta_{P_2^{-1}D_2}\ast\cdots
\ast\delta_{P_k^{-1}D_k}\ast\cdots,
\end{align}
where $\delta_{E}=\frac1{\# E}\sum_{e\in E}\delta_e$, $\# E$ is the cardinality of $E$ and $\delta_{e}$ is the Dirac measure at the
point $e\in\mathbb{R}$.
\par
A Borel probability measure $\mu$ on $\mathbb R$ is called
a spectral measure if $L^2(\mu)$ admits an
orthonormal basis of exponential functions.
Jorgensen and Pedersen \cite{JP98} gave the first example
of a singular continuous spectral measure by constructing
such a basis for the one-fourth Cantor measure.
Strichartz \cite{Str00} subsequently extended this construction
beyond the self-similar setting to a class of Moran measures.
\par
For the three-element digit sets considered here,
several criteria for the spectrality of $\mu_{\{p_n,a_n,b_n\}}$
are known when $\{a_n,b_n\}\equiv\{1,2\}\pmod{3}$
and $p_n\in3\Bbb Z^+$ for every $n\geq1$. For example, Wang et al. \cite{WDL} gave a sufficient condition for $\mu_{\{p_n,a_n,b_n\}}$
to be spectral. An et al. \cite{An-He-He-2019} proved that $\mu_{\{p_n,a_n,b_n\}}$
is a spectral measure if
\begin{align*}
0<{a_n}{b^{-1}_n}<1,\;\;\gcd(a_n,b_n)=1,\;\;\forall\;n\geq 1,\;\;\;\text{and}\;\;\;{b_n}{p^{-1}_n}<1,\quad  n \gtrsim 1.
\end{align*}
Fu et al. \cite{FDLW} derived the same conclusion under the assumptions
\begin{align*}
\sup_n(|a_n|+|b_n|)p_n^{-1}<\infty\;\;\;\text{and}\;\;\;
\lim_{n\to\infty}p_n=\infty.
\end{align*}
Lu et al. \cite{LDZ} further established
a necessary and sufficient condition for the spectrality of  $\mu_{\{p_n,a_n,b_n\}}$ when
\begin{align*}
\sup_n(|a_n|+|b_n|)p_n^{-1}<\infty\;\;\;\text{and}\;\;\; \gcd(a_n,b_n)=1.
\end{align*}
Yan et al. \cite{YAL} obtained two sufficient conditions
for spectrality without the above boundedness assumption.
In all these works, the parameters $a_n$, $b_n$ and $p_n$ are restricted to integers. It is therefore natural to ask whether these results can be extended to real parameters.
\par
Our main goal is to remove the restriction that
$a_n$, $b_n$ and $p_n$ are integers. We begin by deriving necessary conditions for  $\mu_{\{p_n,a_n,b_n\}}$ to be spectral.

\begin{thm}\label{thm1.1}
Let $a_n, b_n, p_n\in \Bbb R\setminus\{0\}$ with $|p_n|>1$. If $\mu_{\{p_n, a_n, b_n\}}$ is a spectral
measure, then $b_na_n^{-1}$ is a rational number and satisfies
\begin{align}\label{(1.3)}
\frac{b_n}{a_n}\in\big(\frac{2+3\Bbb Z}{1+3\Bbb Z}\cup\frac{1+3\Bbb Z}{2+3\Bbb Z}\big),\quad \forall \;n\geq 1.
\end{align}
In this case, we write
\begin{align}\label{(1.4)}
\frac {b_{n}}{a_{n}}=\frac{v_n}{u_n},\;\;\;{\rm where}\;\;u_n,\;v_n\in\Bbb Z\setminus 3\Bbb Z,\; \gcd(u_n, v_n)=1.
\end{align}
Furthermore, if $\frac {a_{n-1}}{a_nu_{n-1}}p_n\in\Bbb Z$ for all $n\geq2$, then
\begin{align}\label{(1.5)}
\frac {a_{n-1}}{a_nu_{n-1}}p_n:=3k_n\;\in 3\Bbb Z\setminus\{0\},\quad n\geq 2.
\end{align}
\end{thm}

\par
By \cite[Theorem 3.26]{Liu},
$\mu_{\{p_n, a_n, b_n\}}$ exists and has compact support if and only if
\begin{align}\label{(1.6)}
\sum_{n=1}^{\infty}\frac{|a_n|+|b_n|}{|P_n|}<\infty.
\end{align}
Our first sufficient condition for spectrality is stated in terms of the growth of $|b_na_n^{-1}|$.

\begin{thm}\label{thm1.2}
Let $a_n, b_n, p_n\in \Bbb R\setminus\{0\}$ satisfy $|p_n|>1$ and \eqref{(1.3)}--\eqref{(1.5)}. Suppose that there exists $M>1$ such that for large $n$,
\begin{align}\label{(1.7)}
|b_na_n^{-1}|\leq M\sqrt n.
\end{align}
Then $\mu_{\{p_n, a_n, b_n\}}$ is a spectral measure with a spectrum $\Lambda=\cup_{k=1}^{\infty}\Lambda_k$, where
\begin{align}\label{(1.8)}
\Lambda_k=\big\{\sum_{j=1}^k\frac {P_ju_j}{3a_j}s_j:\;s_j\in\{0,-1,1\}\big\}.
\end{align}
\end{thm}
\begin{re}\label{re1.3}
Suppose that $p_n=3a_n$ for every $n\geq1$.
The condition $b_np_n^{-1}<1$ in \cite[Theorem 1.3]{An-He-He-2019}
then reduces to $b_na_n^{-1}<3$.
Theorem \ref{thm1.2} allows this ratio to grow as fast as
$\sqrt n$ and dispenses with the coprimality assumption.
\end{re}

\par
The proof of Theorem \ref{thm1.2} reduces to verifying
the hypotheses of Theorem \ref{thmA}, a spectrality
criterion stated in Section \ref{section4}.
We now turn to an application of this criterion
in the integer case.
Several earlier spectrality criteria require both
$\{a_np_n^{-1}\}$ and $\{b_np_n^{-1}\}$ to be bounded
(see \cite[Theorem 1.1]{WDL}, \cite[Theorem 1.3]{An-He-He-2019},
\cite[Theorem 1.1]{FDLW} and \cite[Theorems 1.5 and 1.7]{LDZ}).
The two spectrality criteria in \cite{YAL} allow
$\{b_np_n^{-1}\}$ to be unbounded, but only when
$\{p_n\}$ is itself unbounded.
An et al. \cite[Theorem 5.1]{An-He-He-2019} also established
spectrality criteria that allow $\{b_np_n^{-1}\}$ to be
unbounded even when $\{p_n\}$ is bounded
(see \cite[Example 5.2]{An-He-He-2019}).
However, none of these criteria applies when $\{p_n\}$ is
bounded and $b_np_n^{-1}\to\infty$.
This leads us to the following two questions.
\par
\noindent
$(i)$ \;Can we establish a spectrality criterion that allows $b_np_n^{-1}\asymp\sqrt n$ even when $\{p_n\}$ is bounded?
\par
\noindent
$(ii)$ Can we improve the upper bound on
$\limsup_{n\to\infty}|a_np_n^{-1}|$
in \cite[Theorem~1.7]{LDZ}?
\par
The following theorem gives positive answers to both questions.
\begin{thm}\label{thm1.4}
Let $a_n, b_n\in \Bbb N^+,\; p_n\in 3\Bbb N^+$ satisfy $a_n=1\pmod 3,\; b_n=2\pmod 3$. Assume that $\limsup_{n\to\infty}  a_np_n^{-1}<5/6$, and that there exists  $M>1$ such that $b_np_n^{-1}\leq M\sqrt n$ for large $n$. Then  $\mu_{\{p_n, a_n, b_n\}}$
is a spectral measure with a spectrum
$$
\Lambda=\bigcup_{k=1}^{\infty}\big\{3^{-1}\sum_{i=1}^kP_is_i:
s_i\in\{0,-1, 1\}\big\}.
$$
\end{thm}
\begin{re}\label{re1.5}
In Theorem \ref{thm1.4},  the bound $b_np_n^{-1}\leq M\sqrt n$
may be replaced by $b_na_n^{-1}\leq M\sqrt n$,
since $a_n<p_n$ for large $n$.
\end{re}

The paper is organized as follows. Section \ref{section2} constructs an auxiliary sequence that is crucial for the proofs of Theorems \ref{thm1.2} and \ref{thm1.4}. In Section \ref{section3}, we prove Theorem \ref{thm1.1} and construct an infinite orthogonal set for $\mu_{\{p_n, a_n, b_n\}}$.
The proofs of Theorems \ref{thm1.2} and \ref{thm1.4} are presented in Sections \ref{section4}
and \ref{section5}, respectively.

\section{An auxiliary sequence}\label{section2}

In this section, we construct an auxiliary sequence that plays a key role in the proofs of Theorems \ref{thm1.2} and \ref{thm1.4}.
\begin{thm}\label{thm2.1}
For $q>1,\;r>0,\;x_1>\max\{1,\frac{r}{\log q}\},$ let $c>0$ satisfy
\begin{align}\label{(2.1)}
c<\min\{1,\; (\frac r{e\log q})^r\}.
\end{align}
Define a sequence $\{x_n\}_{n=1}^\infty$ recursively by
\begin{align}\label{(2.2)}
\frac{x_n^{r}}{q^{x_n}}=\frac c{q^{x_{n-1}}}\;\;\;{\rm with}\;\;x_n\in (\frac{r}{\log q},\; \infty),\quad n\geq2.
\end{align}
Then
$$
\lim_{n\to \infty}\frac{x_n}{n\log (n+1)}=\frac{r}{\log q}.
$$
\end{thm}

\begin{proof}
We first show that $\{x_n\}_{n=1}^\infty$ is strictly increasing and satisfies
\begin{align}\label{(2.3)}
x_n\log q=r\log(x_1\cdots x_n)-(n-1)\log c+\log (q^{x_1}x_1^{-r}).
\end{align}
Let $f(x)={x^{r}}{q^{-x}}$ for $x\geq0$. Then $f(x)$ is strictly increasing on $(0, \frac{r}{\log q})$
and strictly decreasing on $(\frac{r}{\log q},\infty)$.
A direct calculation gives $\alpha:=\max_{x\ge0}f(x)=(\frac r{e\log q})^r$.
For $n\geq2$, \eqref{(2.1)} and \eqref{(2.2)} give $f(x_n)<\alpha$. This  guarantees that each
 $x_n$ is uniquely determined in $(\frac{r}{\log q},\infty)$.
Thus, $x_{n+1}>x_n$ if and only if $f(x_{n+1})<f(x_n)$.
Since $x_n>\frac r{\log q}$ for all $n\ge1$, \eqref{(2.1)} implies that $c<x_n^r$. By \eqref{(2.2)},
\begin{align*}
f(x_{n+1})={c}{q^{-x_n}}<{x_n^r}{q^{-x_n}}
=f(x_n).
\end{align*}
Hence $\{x_n\}_{n=1}^\infty$ is strictly increasing.
Taking logarithms in \eqref{(2.2)}, we obtain
\begin{align}\label{(2.4)}
 x_n \log q= x_{n-1}\log q+r\log x_{n}-\log c.
\end{align}
Iterating this relation yields \eqref{(2.3)}.
\par
To prove the theorem, it suffices to show that
\begin{align}\label{(2.5)}
\limsup_{n\to \infty}\frac{x_n}{n\log (n+1)}\leq\frac{r}{\log q}\leq\liminf_{n\to \infty}\frac{x_n}{n\log (n+1)}.
\end{align}
Since $\{x_n\}_{n=1}^\infty$ is strictly increasing,
it follows from \eqref{(2.3)} that
\begin{align*}
x_n\log q\geq(n-1)\log (x_1^rc^{-1})+x_1\log q.
\end{align*}
In particular, there is a constant $b>0$ such that
$x_n>bn$ for all $n\geq1$. Substituting $x_n>bn$  into \eqref{(2.3)} gives
\begin{align*}
x_n\log q>r\log n!+n(r\log b-\log c)+
\log{(cq^{x_1}x_1^{-r})},\quad n\geq1.
\end{align*}
By Stirling's formula, there exist constants $n_1>0$ and  $d_1,\;d_2<0$ such that
\begin{align}\label{(2.6)}
d_1<\log n!-(n+2^{-1})\log(n+1)+n<d_2,\;\;\; n\geq n_1.
\end{align}
Combining the two inequalities above yields
\begin{align*}
\liminf_{n\to \infty}\frac{x_n}{n\log (n+1)}\geq \frac{r}{\log q}\lim_{n\to \infty}
\frac{\log n!}{n\log (n+1)}=\frac{r}{\log q}.
\end{align*}
It remains to prove the first inequality in \eqref{(2.5)}. Since $x_n\rightarrow\infty$, there exists $n_2>0$
such that
$$x_{n+1}\log q\geq 2r\log{x_{n+1}}+2\log(q^{x_1}x_1^{-r}),\quad n\geq n_2.$$
From \eqref{(2.3)} and the above estimate, we deduce that
\begin{align}\label{(2.7)}
 x_{n+1}\log q\leq  2r  \log (x_1\cdots x_n)-2n\log c,\quad n\geq n_2.
\end{align}
Set
$$g(n)=\frac{2n(2r\log\log (n+1)-{\log c})}{(n+1)\log(n+2)\log q},\quad n\geq1.$$
Since $g(n)\to0$, there exists an integer
$N\geq\max\{n_1,n_2\}$ such that
\begin{align}\label{(2.8)}
\log(n+2)\geq {6r}/{\log q}\geq 3g(n), \quad n\geq N.
\end{align}
Choose $A\geq\max\{e,6r/\log q\}$ such that
$x_n\leq An\log(n+1)$ for all $1\leq n\leq N$.
We now show by induction that this estimate holds for all $n\geq1$. Suppose that it holds for $1\leq n\leq m$, where $m\ge N$.
 It follows from \eqref{(2.6)}--\eqref{(2.8)} that
\begin{align*}
x_{m+1}&\leq \frac{2r}{\log q}(m\log A+\log{m!}+\sum_{j=1}^m\log \log(j+1))-2m\frac{\log c}{\log q}\nonumber\\
&\leq (m+1)\log(m+2)(\frac{2r}{\log q}+\frac{2r\log A}{\log q\log(m+2)}+g(m))\\
&\leq A(m+1)\log(m+2).
\end{align*}
This completes the induction. Combining the above estimate with \eqref{(2.3)}, we obtain
\begin{align*}
x_n\log q\leq rn\log A+r\log(n!)
+r\sum_{j=1}^n\log\log(j+1)
-(n-1)\log c+\log(q^{x_1}x_1^{-r}).
\end{align*}
This, together with \eqref{(2.6)}, gives
\begin{align*}
\limsup_{n\to \infty}\frac{x_n}{n\log (n+1)}\leq \frac{r}{\log q}\lim_{n\to \infty}\frac{\log n!}{n\log (n+1)}=\frac{r}{\log q}.
\end{align*}
The proof is complete.
\end{proof}
\par
Theorem \ref{thm2.1} and \eqref{(2.4)} yield the following corollary.
\begin{cor}\label{cor2.2}
With the hypothesis of Theorem \ref{thm2.1}, we have
$$
x_n-x_{n-1}-\frac{r}{\log q}\;\log (n\log n)\;\to\;\frac r{\log q}\log\frac r{\log q}-\frac{\log c}{\log q},\;\;\;n\to \infty.
$$
\end{cor}
\par
The next corollary follows immediately from Theorem \ref{thm2.1}.

\begin{cor}\label{cor2.3}
With the hypothesis of Theorem \ref{thm2.1}, the series $\sum_{n=1}^{\infty}x_n^{-\tau}$ diverges if and only if
$\tau\leq 1$.
\end{cor}

\section{Proof of Theorem \ref{thm1.1} and construction of an infinite orthogonal set}\label{section3}
In this section, we first prove Theorem \ref{thm1.1}, which provides necessary conditions for the spectrality of
$\mu_{\{p_n, a_n, b_n\}}$. We then construct an infinite orthogonal set for this measure. Here a discrete set $\Lambda$ is said to be an orthogonal set for a probability measure $\mu$ on $\Bbb R$ if $E_\Lambda:=\{\exp(2\pi i\lambda x):\lambda\in\Lambda\}$ is an orthogonal family in $L^2(\mu)$. If, in addition,  $E_\Lambda$  is complete in $L^2(\mu)$, then $\Lambda$ is called a spectrum of $\mu$ and $\mu$ a spectral measure.
\par
We begin by characterizing the zero set of the mask polynomial
given by
\begin{align*}
M_{a,b}(x)=\frac 13(1+e^{2\pi iax}+e^{2\pi ibx}),\qquad a,b\in\Bbb R\setminus\{0\}.
\end{align*}
Let $\mathcal Z_f$ denote the zero set of $f$. The following lemma gives a necessary and sufficient condition for ${\mathcal Z}_{M_{a,b}}$ to be nonempty.

\begin{lemma}\label{lem3.1}
${\mathcal Z}_{M_{a,b}}\neq \emptyset$ if and only if
$\frac ba\in(\frac{2+3\Bbb Z}{1+3\Bbb Z}\cup\frac{1+3\Bbb Z}{2+3\Bbb Z}).$
\end{lemma}
\begin{proof}
It is easy to check that
\begin{align}\label{(3.1)}
1+e^{2\pi i\theta_1}+e^{2\pi i\theta_2}=0\quad \Longleftrightarrow\quad (\theta_1,\;\theta_2)\in \{(\frac 13,\;\frac 23),
(\frac 23,\;\frac 13)\}+\Bbb Z^2.
\end{align}
The necessity  follows directly from \eqref{(3.1)}.
For the sufficiency, suppose that
$\frac{b}{a}=\frac{3q+h_1}{3p+h_2}$ for some $p,q\in\mathbb{Z}$ and $\{h_1,h_2\}=\{1,2\}$. A simple calculation gives
$M_{a,b}(\frac {3p+h_2}{3a})=0$, and hence $\mathcal{Z}_{M_{a,b}}$ is not empty.
\end{proof}
\par
We now give an explicit formula for $\mathcal Z_{M_{a,b}}$
when it is nonempty.

\begin{pro}\label{pro3.2}
Let $a, b\in \Bbb R\setminus\{0\}$. Suppose that $\frac b a=\frac{v}{u}$ for some coprime integers
$u, v$ satisfying $\{u,v\}=\{1,2\}\pmod 3$. Then
\begin{align*}
{\mathcal Z}_{M_{a, b}}=\frac{u}{3a}(\Bbb Z\setminus 3\Bbb Z)=\frac{v}{3b}(\Bbb Z\setminus  3\Bbb Z).
\end{align*}
\end{pro}

\begin{proof}
Since the second equality follows directly from $bu=av$, it suffices to prove the first.
Let $x\in \mathcal Z_{M_{a,b}}$. By \eqref{(3.1)}, there are $m,\; n\in \Bbb Z\setminus 3\Bbb Z$ such that
$3ax=m$ and $3bx=n$. Thus $un=vm$. Since $\gcd(u,v)=1$ and $m\notin3\Bbb Z$, we have
$m=uk$ and $n=vk$ for some $k\in\Bbb Z\setminus3\Bbb Z$.  Hence
$$
x=\frac{m}{3a}=\frac{uk}{3a}\in\frac{u}{3a}(\Bbb Z\setminus 3\Bbb Z).
$$
\par
Conversely, let $x=\frac{uk}{3a}$ with
$k\in\Bbb Z\setminus 3\Bbb Z.$ Then
$ax=\frac{uk}{3}$ and $bx=\frac{vk}{3}$. It follows from  $\{u,v\}\equiv \{1,2\}\pmod 3$ that
$\{uk,\ vk\}\equiv \{1,2\}\pmod 3.$
By \eqref{(3.1)},
$x\in \mathcal Z_{M_{a,b}}$. This completes the proof.
\end{proof}

For a probability measure $\mu$ on $\Bbb R$, we use the convention
$\hat\mu(\xi)=\int_{\Bbb R}e^{2\pi i\xi x}\,d\mu(x)$.
It follows directly that $\Lambda$ is an orthogonal set for $\mu$
if and only if
$(\Lambda-\Lambda)\setminus\{0\}\subseteq\mathcal Z_{\hat\mu}$.
We now prove Theorem \ref{thm1.1}.

\begin{proof}[Proof of Theorem \ref{thm1.1}]
Write $\mu=\mu_{\{p_n,a_n,b_n\}}$ and let $\Lambda$ be a spectrum of $\mu$.
A direct calculation gives that
\begin{align*}
\hat\mu(\xi)=\prod_{j=1}^\infty M_{a_j,b_j}(P_j^{-1}\xi)\quad \text{and}\quad \mathcal{Z}_{\hat\mu}
=\bigcup_{j=1}^\infty P_j\mathcal{Z}_{M_{a_j,b_j}}.
\end{align*}
By orthogonality, we have
$(\Lambda-\Lambda)\setminus\{0\}\subseteq\mathcal Z_{\hat\mu}$.
\par
Suppose that \eqref{(1.3)} fails for some $j_0\geq1$. By Lemma \ref{lem3.1},  $\mathcal{Z}_{M_{a_{j_0},b_{j_0}}}=\emptyset$. Hence $\mathcal Z_{\hat\mu}=\mathcal Z_{\hat\omega_{j_0}}$,
where $\omega_n$ denotes the convolution in \eqref{(1.2)}
with the $n$th factor omitted. It follows that  $\Lambda$
is also an orthogonal set for $\omega_{j_0}$. Since $\mu=\delta_{P_{j_0}^{-1}D_{j_0}}*\omega_{j_0}$,  \cite[Lemma~2.2]{Dai_He_Lau} implies that $\Lambda$ cannot be a spectrum of $\mu$. This contradiction proves \eqref{(1.3)}.
\par
We now prove \eqref{(1.5)} under the additional assumption that
$\frac{p_na_{n-1}}{a_nu_{n-1}}\in\mathbb Z$ for every $n\geq2$.
Suppose that $3\nmid\frac{p_{n_0}a_{n_0-1}}{a_{n_0}u_{n_0-1}}$
for some $n_0\geq2$. By Proposition \ref{pro3.2},
\begin{align*}
P_{n_0}\mathcal{Z}_{M_{a_{n_0},b_{n_0}}}=(u_{n_0}\frac {p_{n_0}a_{n_0-1}}{a_{n_0}u_{n_0-1}})\frac{P_{n_0-1}u_{n_0-1}}
{3a_{n_0-1}}(\Bbb Z\setminus 3\Bbb Z).
\end{align*}
Since $3\nmid u_{n_0}$ by \eqref{(1.4)}, the integer in parentheses
belongs to $\mathbb Z\setminus3\mathbb Z$.
Thus the right-hand side of the above equation is  contained in $\frac{P_{n_0-1}u_{n_0-1}}{3a_{n_0-1}}(\Bbb Z\setminus 3\Bbb Z)$.
By Proposition \ref{pro3.2} and the definition of $\omega_{n_0}$,
$$
P_{n_0}\mathcal Z_{M_{a_{n_0},b_{n_0}}}
\subseteq P_{n_0-1}\mathcal Z_{M_{a_{n_0-1},b_{n_0-1}}}
\subseteq\mathcal Z_{\hat\omega_{n_0}},
$$
which implies that $\mathcal Z_{\hat\mu}=\mathcal Z_{\hat\omega_{n_0}}$. Therefore
$\Lambda$ is also an orthogonal set for $\omega_{n_0}$. Since $\mu=\delta_{P_{n_0}^{-1}D_{n_0}}*\omega_{n_0}$,
the same argument shows that $\Lambda$ cannot be a spectrum of $\mu$,
a contradiction.
\end{proof}

The following example is a direct application of Theorem \ref{thm1.1}.
\begin{ex}\label{Exam3.3}
The Moran measure
$$
\mu=\delta_{3^{-1}\{0,\;1,\;4\}}\ast
\delta_{3^{-2}\{0,\;1,\;2\}}\ast\delta_{3^{-3}\{0,\;1,\;2\}}
\ast\delta_{3^{-4}\{0,\;1,\;2\}}\ast\cdots
$$
is not spectral, since $b_1/a_1=4$ does not satisfy \eqref{(1.3)}.
\end{ex}

\par
To construct an infinite orthogonal set for $\mu_{\{p_n,a_n,b_n\}}$,
we first give an explicit spectrum of each finite convolution $\mu_k$.
\begin{lemma}\label{lem3.4}
Let $a_n, b_n, p_n\in \Bbb R\setminus\{0\}$ satisfy $|p_n|>1$ and \eqref{(1.3)}--\eqref{(1.5)}. For  $k\geq1$, let $\mu_k$ and $\Lambda_k$ be defined by
\eqref{(1.1)} and \eqref{(1.8)}, respectively. Then $\Lambda_k$ is a spectrum of $\mu_k$.
\end{lemma}

\begin{proof}
By Proposition \ref{pro3.2} and the product structure of $\hat\mu_k$,
\begin{align*}
\mathcal{Z}_{\hat\mu_{k}}=\bigcup_{j=1}^k
\frac{P_ju_j}{3a_j}(\Bbb Z\setminus 3\Bbb Z).
\end{align*}
Let $(s_j^{(1)})_{j=1}^k$ and $(s_j^{(2)})_{j=1}^k$ be two distinct elements of $\{0,\pm1\}^k$. Set
$$
\lambda_i=\sum_{j=1}^k\frac{P_j u_j}{3a_j}s_j^{(i)}
\quad(i=1,2),\qquad
m=\min\{j:s_j^{(1)}\ne s_j^{(2)}\}.
$$
By the choice of $m$,
\begin{align*}
\lambda_1-\lambda_2=\frac{P_{m}u_{m}}{3a_{m}}
\big((s_{m}^{(1)}-s_{m}^{(2)})
+\sum_{j=m+1}^k\frac{P_ja_{m}u_j}{P_{m}a_ju_{m}}
(s_j^{(1)}-s_j^{(2)})\big).
\end{align*}
Here and below, empty sums are understood to be zero.
It follows from  \eqref{(1.5)} that
\begin{align}\label{(3.2)}
\frac{P_ja_{m}}{a_jP_{m}}=
\prod_{i=m}^{j-1}u_{i}\prod_{\ell=m+1}^j(3k_{\ell}),\quad j>m\geq1.
\end{align}
Since $s_m^{(1)}-s_m^{(2)}\not\equiv0\pmod 3$,
the two preceding equalities imply that
$$
\lambda_1-\lambda_2\in\frac{P_{m}u_{m}}{3a_{m}}(\Bbb Z\setminus 3\Bbb Z)\subseteq \mathcal{Z}_{\hat\mu_k}.
$$
In particular, $\lambda_1\ne\lambda_2$.
Hence $\#\Lambda_k=3^k$ and $\Lambda_k$ is an orthogonal set for $\mu_k$.
\par
We next show that $\#\operatorname{supp}\mu_k=3^k$. By \eqref{(1.3)} and \eqref{(1.4)},
$$
\operatorname{supp}\mu_k=\big\{\sum_{j=1}^k\frac {a_j}{P_j}r_j:r_j\in\{0,\;1,\;\frac{v_j}{u_j}\}\big\},
$$
where $\{u_j,v_j\}\equiv\{1,2\}\pmod{3}$ with
$\gcd(u_j, v_j)=1$. Obviously, $\#\operatorname{supp}\mu_k\leq 3^k$. Suppose that $\#\operatorname{supp}\mu_k<3^k$.
Then two distinct vectors $(s_j)_{j=1}^k$ and $(t_j)_{j=1}^k$ with
$s_j,t_j\in\{0,1,v_j/u_j\}$ represent the same point, so
$$
\sum_{j=1}^k\frac{a_j}{P_j}(s_j-t_j)=0.
$$
Let $\tau=\max\{j:s_j\ne t_j\}$. Multiplying by $P_\tau/a_\tau$ gives
$$
  s_\tau-t_\tau
  =-\sum_{j=1}^{\tau-1}\frac{P_\tau a_j}{P_j a_\tau}(s_j-t_j).
$$
For $j<\tau$, \eqref{(3.2)} gives $P_\tau a_j/(P_j a_\tau)\in 3u_j\mathbb Z$.
Since $u_j(s_j-t_j)\in\mathbb Z$, each summand belongs to $3\mathbb Z$.
It follows that $u_\tau(s_\tau-t_\tau)\in 3\mathbb Z$.
On the other hand, $s_\tau\ne t_\tau$, so
$$
  u_\tau(s_\tau-t_\tau)
  \in\{\pm u_\tau,\pm v_\tau,\pm(u_\tau-v_\tau)\}
  \subseteq\mathbb Z\setminus 3\mathbb Z,
$$
a contradiction. This proves that $\#\operatorname{supp}\mu_k=3^k$.
\par
Since $\dim L^2(\mu_k)=3^k=\#\Lambda_k$,
we  conclude that $\Lambda_k$ is a spectrum of $\mu_k$.
\end{proof}

We now use these finite spectra to construct an infinite orthogonal set for $\mu_{\{p_n,a_n,b_n\}}$.

\begin{thm}\label{thm3.5}
Let $a_n, b_n, p_n\in \Bbb R\setminus\{0\}$ satisfy $|p_n|>1$ and \eqref{(1.3)}--\eqref{(1.5)}. Suppose that there exist  $M>1$ and $\rho \in (0, 3)$ such that
$|{b_n}{a^{-1}_n}|\leq M\rho^n$ for $n\gtrsim 1$. Then\\
$(i)$\;\;The Moran measure $\mu_{\{p_n, a_n, b_n\}}$ defined by \eqref{(1.2)} has compact support; \\
$(ii)$\;$\Lambda=\cup_{k=1}^{\infty}\Lambda_k$ is an orthogonal set for $\mu_{\{p_n, a_n, b_n\}}$, where $\Lambda_k$
is defined by \eqref{(1.8)}.
\end{thm}

\begin{proof}
By \eqref{(1.5)}, we have $|a_nP_n^{-1}|\leq3^{1-n}|a_1p_1^{-1}|$ for every $n\geq1$.
Thus,
$$
|\frac {b_n}{P_n}|=|\frac{b_n}{a_n}||\frac {a_n}{P_n}|\leq M\rho^n|\frac{a_n}{P_n}|\lesssim (\frac{\rho}3)^n,\quad n\gtrsim 1.
$$
Since $\rho<3$, the above estimates imply \eqref{(1.6)},
which proves $(i)$.
\par
By Lemma \ref{lem3.4}, the proof of $(ii)$ is straightforward, so we omit the details.
\end{proof}

\section{Proof of Theorem \ref{thm1.2}}\label{section4}
In Theorem \ref{thm3.5}, we constructed an infinite orthogonal
set $\Lambda$ for $\mu_{\{p_n,a_n,b_n\}}$.
In this section, we prove that, under the stronger growth
condition \eqref{(1.7)}, $\Lambda$ is a spectrum of this measure. To this end, we use the following criterion, whose underlying idea goes back to \cite{DHL13}. This criterion is also a consequence of \cite[Corollary 1.7]{DLWYY}. For the sake of completeness, we include a proof here.
\par

\begin{thmx}\label{thmA}
Let $\mu_k$ and $\mu_{\{p_n, a_n,b_n\}}$ be defined by \eqref{(1.1)} and \eqref{(1.2)}, respectively, and assume
that \eqref{(1.6)} holds. Put $\mu_{>k}=\delta_{P_{k+1}^{-1}D_{k+1}}\ast
\delta_{P_{k+2}^{-1}D_{k+2}}\ast\cdots$. Suppose that  there exists a sequence $\{\Lambda_{n_j}\}_{j=1}^\infty$ with $0\in\Lambda_{n_j}\subseteq \Lambda_{n_{j+1}}\subset \Bbb R$ such that $\Lambda_{n_j}$ is a spectrum of $\mu_{n_j}$, and that there exists  $\delta>0$  such that for any $\varepsilon>0$, one can find  $\{k_j\}_{j=1}^{\infty}\subseteq\{n_j\}_{j=1}^{\infty}$   and a non-negative sequence $\{\tau_j\}_{j=1}^{\infty}$ with $\sum \tau_j=\infty$, which  satisfy
\begin{align}\label{(4.1)}
\inf_{|\xi|<\delta,\;\lambda\in \Lambda_{k_j}}\;|\hat{\mu}_{>k_{j+1}}(\xi+\lambda)|^2>
e^{-\varepsilon},\quad j\gtrsim 1,
\end{align}
and
\begin{align}\label{(4.2)}
\inf_{|\xi|<\delta,\;\lambda\in \Lambda_{k_{j+1}}\setminus \Lambda_{k_j}}\;|\hat{\mu}_{>k_{j+1}}(\xi+\lambda)|^2\geq
\tau_{j+1},\quad j\gtrsim 1.
\end{align}
Then $\mu_{\{p_n, a_n,b_n\}}$ is a spectral measure with a spectrum $\Lambda=\cup_{j=1}^{\infty}\Lambda_{n_j}$.
\end{thmx}
\begin{proof}
For each $n\geq1$, the hypothesis with $\varepsilon=1/n$
yields a subsequence $\{k_j(n)\}$ of $\{n_j\}$ and a nonnegative
sequence $\{\tau_j(n)\}$ with $\sum_j\tau_j(n)=\infty$ such that \eqref{(4.1)} and \eqref{(4.2)} hold for all sufficiently large $j$.
\par
Set $c_0=1$. Given $c_{n-1}$, we may discard finitely many
initial pairs $(k_j(n),\tau_j(n))$ and renumber the rest
so that \eqref{(4.1)} and \eqref{(4.2)} hold for all
$j\geq c_{n-1}$. For $n\geq2$, since $k_j(n)\to\infty$,
we may further assume that
$k_{c_{n-1}}(n)>k_{c_{n-1}}(n-1)$.
Choose an integer $c_n>c_{n-1}$ such that
$$
\sum_{j=c_{n-1}+1}^{c_n}\tau_j(n)\geq1.
$$
Let $m_1<m_2<\cdots$ be the elements of the set
$$
\bigcup_{n=1}^{\infty}
\{k_j(n):c_{n-1}<j\leq c_n,\;\tau_j(n)>0\}.
$$
For each such $m_r=k_j(n)$,  put
$\kappa_r=\min\{e^{-1/n},\tau_j(n)\}$. A direct verification shows that the hypotheses of \cite[Corollary 1.7]{DLWYY} are satisfied.
Hence Theorem \ref{thmA} follows.
\end{proof}
\par
We now turn to the proof of Theorem \ref{thm1.2}.
\begin{proof}[Proof of Theorem \ref{thm1.2}]
By Theorem \ref{thm3.5},  $\mu_{\{p_n, a_n, b_n\}}$ is a compactly supported Moran measure. To prove its spectrality, it suffices
to verify   the hypotheses of Theorem \ref{thmA}. The sets $\Lambda_k$ defined by \eqref{(1.8)} satisfy
$0\in\Lambda_k\subseteq\Lambda_{k+1}$ for every $k\geq1$.
By Lemma \ref{lem3.4}, $\Lambda_k$ is a spectrum  of $\mu_k$. Put $\delta=\frac16$ and let $\varepsilon\in(0,1)$ be arbitrary.
Our goal is to construct a strictly increasing sequence
$\{k_j\}$ of positive integers and a nonnegative sequence
$\{\tau_j\}$ with $\sum_{j=1}^{\infty}\tau_j=\infty$ such
that \eqref{(4.1)} and \eqref{(4.2)} hold.
Set $q=9$, $r=1$, and $c=\frac{\varepsilon}{25\pi^2M^2}$,
where $M$ is the constant in \eqref{(1.7)}. Then $c$ satisfies \eqref{(2.1)}.
Fix $x_1>1$ and let $\{x_j\}$ be the
sequence defined in Theorem \ref{thm2.1}.
In this case, \eqref{(2.2)} reduces to
\begin{align}\label{(4.3)}
\frac{x_j}{9^{x_j-x_{j-1}}}=c
=\frac{\varepsilon}{25\pi^2M^2},\qquad j\geq2.
\end{align}
Let $k_j=\lfloor x_j\rfloor$. By \eqref{(4.3)}, $x_j-x_{j-1}>1$, so $\{k_j\}$ is strictly increasing.
\par
We first verify \eqref{(4.1)}. For $|\xi|\leq 1/6$ and $\lambda\in\Lambda_{k_j}$, write
$$
\lambda=\sum_{i=1}^{k_j}\frac{P_i u_i}{3a_i}s_i,
\qquad s_i\in\{0,\pm1\},
$$
and set $A_j:=|\hat\mu_{>k_{j+1}}(\xi+\lambda)|$.
Taking the real part of each factor in the product
representation of $\hat\mu_{>k_{j+1}}$, we have
\begin{align}\label{(4.4)}
A_j\geq\exp\{\sum_{n=k_{j+1}+1}^{\infty}
\log(1-\frac23\Delta_n)\},
\qquad j\gtrsim1,
\end{align}
where $\Delta_n:=\sin^2\frac{\pi a_n}{P_n}(\xi+\lambda)+\sin^2\frac {\pi b_n}{P_n}(\xi+\lambda)$. To estimate $\Delta_n$, we first use \eqref{(3.2)} to obtain
\begin{align*}
|\frac{P_mu_m}{a_m3^m}|\geq |\frac{P_m}{a_m3^m}|\geq |\frac{P_nu_n}{a_n3^n}| ,\quad m>n\geq1.
\end{align*}
It follows that
$$
|\xi+\lambda|
<\frac13+\frac13|\frac{P_{k_j}u_{k_j}}{a_{k_j}}|
\sum_{i=1}^{k_j}3^{i-k_j}
<\frac13+\frac12|\frac{P_{k_j}u_{k_j}}{a_{k_j}}|.
$$
For $n>k_j$, the above estimate and \eqref{(3.2)} give
\begin{align*}
|{a_n}{P^{-1}_n}(\xi+\lambda)|<(3^{-k_j}|{a_1}{p^{-1}_1}|
+2^{-1})3^{k_j-n}.
\end{align*}
Combining this with \eqref{(1.7)} and the fact that
$k_j\to\infty$, we get
\begin{align}\label{(4.5)}
|{a_n}{P^{-1}_n}(\xi+\lambda)|< 5\cdot{3^{k_j-n-2}}\;\;{\rm and}\;\;
|{b_n}{P^{-1}_n}(\xi+\lambda)|< 5M\sqrt{n}\cdot{3^{k_j-n-2}}
\end{align}
for $n>k_j$, $j\gtrsim1$.
The inequality $|\sin x|\leq|x|$, together with
\eqref{(4.5)}, yields
\begin{align}\label{(4.6)}
\Delta_n&\leq {25\pi^2}{9^{k_j-n-2}}(1+M^2n),
\qquad n>k_{j+1}.
\end{align}
Since the right-hand side of \eqref{(4.6)} is decreasing
in $n$, we have
\begin{align*}
\Delta_n\leq \frac {25\pi^2}{81}\big(\frac{1}{9^{k_{j+1}-k_j+1}}+M^2
\frac{k_{j+1}+1}{9^{k_{j+1}-k_j+1}}\big)\leq \frac{25\pi^2}{81}\big(\frac{1+M^2}{9^{k_{j+1}-k_j+1}}+\frac {\varepsilon}{25\pi^2}\big),
\end{align*}
where the last inequality follows from \eqref{(4.3)}
and the definition of $k_j$. By Corollary \ref{cor2.2},
$k_{j+1}-k_j\to\infty$
as $j\to\infty$. Hence $\Delta_n<1/2$ for $n>k_{j+1}$ and $j\gtrsim1$. Since $\log(1-\frac23x)\geq-x$ for $0\leq x\leq1/2$, \eqref{(4.4)} and \eqref{(4.6)} give
\begin{align}\label{(4.7)}
A_j\geq \exp\big\{-\frac{25\pi^2}{81}\sum_{n>k_{j+1}}\frac 1{9^{n-k_j}}-\frac{25\pi^2M^2}{81}
\sum_{n>k_{j+1}}\frac{n}{9^{n-k_j}}\big\},
\quad j\gtrsim 1.
\end{align}
Summing the geometric series in \eqref{(4.7)}, we obtain
$$
\frac{25\pi^2}{81}\sum_{n>k_{j+1}}\frac{1}{9^{n-k_j}}
=\frac{25\pi^2}{648}\frac{1}{9^{k_{j+1}-k_j}}.
$$
For the second sum, the identity
$\sum_{\ell=1}^{\infty}\ell x^\ell=x/(1-x)^2$ with $x=1/9$
yields
\begin{align*}
\frac{25\pi^2M^2}{81}\sum_{n>k_{j+1}}\frac{n}{9^{n-k_j}}
=\frac{25\pi^2M^2}{81\cdot9^{k_{j+1}-k_j}}
(\frac{k_{j+1}}8+\frac9{64})<\frac{\varepsilon}{72}
+\frac{25\pi^2M^2}{576\cdot9^{k_{j+1}-k_j}},
\end{align*}
where  we have again used \eqref{(4.3)}. The above estimates and \eqref{(4.7)}  imply that
\begin{align}\label{(4.8)}
A_j^2=|\hat\mu_{>k_{j+1}}(\xi+\lambda)|^2> e^{-\varepsilon},\quad |\xi|< 1/6 ,\;\;\lambda\in\Lambda_{k_j},\;\;j\gtrsim 1.
\end{align}
This proves \eqref{(4.1)}.
\par
It remains to construct $\{\tau_j\}$ with
$\sum_{j=1}^{\infty}\tau_j=\infty$ such that
\eqref{(4.2)} holds. For $|\xi|<1/6$ and
$\lambda\in \Lambda_{k_{j+1}}$, write
$$
\hat\mu_{k_{j+1}<n\leq k_{j+2}}(\xi+\lambda)
:=\prod_{n=k_{j+1}+1}^{k_{j+2}}
\frac13\big(1+e^{2\pi i\frac{a_n}{P_n}(\xi+\lambda)}
+e^{2\pi i\frac{b_n}{P_n}(\xi+\lambda)}\big).
$$
Taking the real part of each factor and using \eqref{(4.5)}, we obtain
$$
|1+e^{2\pi i \frac {a_n}{P_n}(\xi+\lambda)}+e^{2\pi i \frac {b_n}{P_n}(\xi+\lambda)}|\geq \cos(2\pi\frac {a_n}{P_n}(\xi+\lambda))
>\cos\frac{10\pi}{3^{n-k_{j+1}+2}}
$$
for $n>k_{j+1}$ and $j\gtrsim1$. Thus,
\begin{align*}
|\hat\mu_{k_{j+1}<n\leq k_{j+2}}(\xi+\lambda)|^2
\geq c_1^2\,9^{-(k_{j+2}-k_{j+1})},
\quad |\xi|<1/6,\;\lambda\in\Lambda_{k_{j+1}},\;j\gtrsim1,
\end{align*}
where $c_1:=\prod_{k=3}^{\infty}\cos\frac{10\pi}{3^k}$.
Note that $\hat\mu_{>k_{j+1}}
=\hat\mu_{k_{j+1}<n\leq k_{j+2}}\hat\mu_{>k_{j+2}}$. By the preceding estimate and \eqref{(4.8)}, we have
\begin{align*}
|\hat\mu_{>k_{j+1}}(\xi+\lambda)|^2
>c_1^2 e^{-\varepsilon}9^{-(k_{j+2}-k_{j+1})}
=:\tau_{j+1},
\end{align*}
for $|\xi|<1/6$, $\lambda\in\Lambda_{k_{j+1}}$ and $j\gtrsim1$.
This proves \eqref{(4.2)} with $\delta=1/6$.
Finally, using $k_{j+2}-k_{j+1}\leq x_{j+2}-x_{j+1}+1$
and \eqref{(4.3)}, we get
$$
\tau_{j+1}\geq\frac{c\,c_1^2e^{-\varepsilon}}{9x_{j+2}}.
$$
Thus $\sum_j\tau_j=\infty$ by Corollary \ref{cor2.3}.
Theorem \ref{thm1.2} follows from Theorem \ref{thmA}.
\end{proof}

To illustrate Theorem \ref{thm1.2} more concretely,
we give the following two examples.
\begin{ex}\label{Exam4.1}
For $\rho\geq1$, let $p_n=3\rho(3n+2)$, $a_n=\rho^n(3n+2)$ and $b_n=\rho^n(3\lfloor n^{3/2}\rfloor+1)$.
Then $\mu_{\{p_n, a_n, b_n\}}$ is a spectral measure.
\end{ex}
\begin{proof}
Write
$$
\frac{b_n}{a_n}
=\frac{3\lfloor n^{3/2}\rfloor+1}{3n+2}
=\frac{v_n}{u_n},
$$
where $u_n$ and $v_n$ are relatively prime positive integers.
It follows that $u_n+v_n\equiv0\pmod 3$ and hence
$\{u_n,v_n\}\equiv\{1,2\}\pmod 3$.
Since $u_{n-1}\mid(3n-1)$ for $n\geq2$, we have
$$
\frac{a_{n-1}p_n}{a_nu_{n-1}}
=3\frac{3n-1}{u_{n-1}}\in3\Bbb N^+.
$$
Moreover, $|b_n/a_n|\leq \sqrt n$, so the conclusion follows from Theorem \ref{thm1.2}.
\end{proof}

\begin{ex}\label{Exam4.2}
The measure
$$
\mu=\delta_{{(3\cdot2)}^{-1}\{0,2,1\}}\ast\delta_{(3^2\cdot 2^3)^{-1}\{0,2^2,5\}}\ast\delta_{(3^3\cdot2^6)^{-1}\{0,2^3,1\}}
\ast\delta_{(3^4\cdot2^{10})^{-1}\{0,2^4,5\}}\ast\cdots
$$
is  spectral by Theorem \ref{thm1.2} with $p_n=3\cdot2^n$,
$a_n=2^n$, $b_{2n-1}=1$ and $b_{2n}=5$.
\end{ex}

\section{Proof of Theorem \ref{thm1.4}}\label{section5}
A key difference between Theorems \ref{thm1.2} and
\ref{thm1.4} is that the latter does not require the
divisibility condition \eqref{(1.5)} on $p_n$.
In the proof of Theorem \ref{thm1.2}, this condition
was used to derive \eqref{(4.5)}.
To prove Theorem \ref{thm1.4}, we need to verify
\eqref{(4.2)} without assuming \eqref{(1.5)}.
The main difficulty is to ensure that the first factor
in the infinite product for
$\hat\mu_{>k_{j+1}}(\xi+\lambda)$ is uniformly bounded
away from zero.
To this end, we modify the construction of the sequence
$\{k_j\}$ in Section \ref{section4}.
\par
Since $\limsup_{n\to\infty}a_np_n^{-1}<5/6$, we may choose
$\delta_1\in(0,1/2)$ such that
$a_np_n^{-1}<\frac56(1-2\delta_1)$ for  large $n$.
Fix an integer $s\geq100$ such that $5/6^{s+1}<\delta_1$.
Let $M$ be the constant in Theorem \ref{thm1.4}.
Fix $x_1>1$ and, for any $\varepsilon\in(0,1)$, put
\begin{align}\label{(5.1)}
c=\frac{8\varepsilon}{9^{s+2}\pi^2M^2}.
\end{align}
Then $c$ satisfies \eqref{(2.1)} with $q=9$ and $r=1$.
By Theorem \ref{thm2.1}, there exists a strictly increasing
sequence $\{x_j\}$ satisfying
\begin{align}\label{(5.2)}
\frac{x_j}{9^{x_j-x_{j-1}}}=c,\qquad j\geq2.
\end{align}
\par
Set $k_j=\lfloor x_j\rfloor$.
Our aim is to construct a strictly increasing sequence
$\{y_j\}_{j=j_0}^{\infty}$ of positive integers satisfying
the following two conditions.
\par
\noindent
$(i)$ The sequence $\{y_j\}$ plays the same role in the
proof of Theorem \ref{thm1.4} as $\{k_j\}$ does in the
proof of Theorem \ref{thm1.2}.
\par
\noindent
$(ii)$ The series $\sum_{j\geq j_0}9^{-(y_{j+1}-y_j)}$
diverges.
\par
To ensure $(i)$, we choose $y_j+1$ from
$\mathcal M_j:=k_j+\{-s,-s+1,\ldots,0\}$
(see Lemma \ref{lem5.1}).
For any such choice, $y_{j+1}-y_j\leq k_{j+1}-k_j+s$,
so $(ii)$ follows from \eqref{(5.2)} and
Corollary \ref{cor2.3}.

\begin{lemma}\label{lem5.1}
Let $a_n, b_n\in \Bbb N^+,\; p_n\in 3\Bbb N^+$ satisfy $a_n\equiv1\pmod 3, b_n\equiv2\pmod 3$, and let
$\Lambda_m=\{3^{-1}\sum_{i=1}^m P_is_i:s_i\in\{0,-1, 1\}\}$. Suppose that there exists $\delta_1\in(0,\frac12)$ such that $a_np_n^{-1}<\frac 56(1-2\delta_1)$ for large $n$.
 Fix an integer $s\geq100$ such that $5/6^{s+1}<\delta_1$.
Let $\{x_j\}$ be given by \eqref{(5.2)} and set
$k_j=\lfloor x_j\rfloor$. Then there exist an integer $j_0>1$ and a strictly increasing
sequence $\{y_j\}_{j=j_0}^{\infty}$ of positive integers
such that for every $j\geq j_0$, $y_j+1\in\mathcal M_j=\{k_j-s,\ldots,k_j\}$, and
\begin{align}\label{(5.3)}
K_j:=|\frac{a_{y_j+1}}{p_{y_j+1}}\frac{\xi+\lambda}{P_{y_j}}|
<\frac 13(1-\delta_1), \quad |\xi|<1/6
,\;\; \lambda\in \Lambda_{y_j}.
\end{align}
\end{lemma}

\begin{proof}
By Theorem \ref{thm2.1} and Corollary \ref{cor2.2},
we may choose an integer $j_0>1$ such that
$k_{j_0}>4s$, $k_{j+1}-k_j>s$ for all $j\geq j_0$, and
$a_np_n^{-1}<\frac56(1-2\delta_1)$ for all $n\geq k_{j_0}-s$.
For each $j\geq j_0$, we choose $y_j+1\in\mathcal M_j$
as follows.
\par
If $p_n=3$ for some $n\in\mathcal M_j$, take $y_j+1$
to be any such $n$. Since $0<a_{y_j+1}<p_{y_j+1}=3$ and
$a_{y_j+1}\equiv1\pmod3$, we have $a_{y_j+1}=1$.
For $m\geq1$, $|\xi|<1/6$ and $\lambda\in\Lambda_m$,
a direct calculation gives
\begin{align}\label{(5.4)}
|\frac{\xi+\lambda}{P_m}|<\frac 16(\frac 1{3^m}+\sum_{i=1}^{m}\frac 2{3^{m-i}})<\frac 12.
\end{align}
Taking $m=y_j$ in \eqref{(5.4)}, we obtain
$K_{j}<1/6<(1-\delta_1)/3$ for $|\xi|< 1/6$ and $\lambda\in \Lambda_{y_{j}}$.
\par
If $p_n\ne3$ for every $n\in\mathcal M_j$,
take $y_j+1=k_j$. Then $p_n\geq6$ for $y_j-s+1\leq n\leq y_j+1$ and $a_{y_j+1}p_{y_j+1}^{-1}<\frac56(1-2\delta_1)$.
For $|\xi|<1/6$ and $\lambda\in\Lambda_{y_j}$, we have
\begin{align*}
K_j
&\leq\frac5{18}(1-2\delta_1)
\big(1+\sum_{i=1}^{y_j-1}
\frac1{p_{i+1}\cdots p_{y_j}}
+\frac1{2P_{y_j}}\big)\\
&\leq\frac5{18}(1-2\delta_1)
\big(1+\sum_{i=1}^{y_j-s-1}
\frac1{3^{y_j-i-s}6^s}
+\sum_{i=y_j-s}^{y_j-1}\frac1{6^{y_j-i}}
+\frac1{2\cdot3^{y_j-s}6^s}\big).
\end{align*}
Summing the geometric series and using
$5/6^{s+1}<\delta_1$, we obtain
$$
K_j<\frac5{18}(1-2\delta_1)
(\frac65+\frac1{2\cdot6^s})
<\frac13(1-\delta_1).
$$
\par
Consequently, \eqref{(5.3)} holds in both cases. Since $y_{j+1}-y_j\geq k_{j+1}-k_j-s>0$ for every
$j\geq j_0$, the sequence $\{y_j\}_{j=j_0}^{\infty}$
is strictly increasing.
\end{proof}

Finally, we prove Theorem \ref{thm1.4}.

\begin{proof}[Proof of Theorem \ref{thm1.4}]
It suffices to verify the hypotheses of Theorem \ref{thmA}. Since $p_n\geq3$, the bounds on $a_np_n^{-1}$ and
$b_np_n^{-1}$ imply \eqref{(1.6)}.
The sets $\Lambda_k$ defined in Lemma \ref{lem5.1} satisfy
$0\in\Lambda_k\subseteq\Lambda_{k+1}$ for every $k\geq1$.
By \cite[Lemma 2.2]{WDL}, $\Lambda_k$ is a spectrum of
$\mu_k$.  Recall that $\delta_1\in(0,1/2)$ was chosen so that
$a_np_n^{-1}<\frac56(1-2\delta_1)$  for large $n$. Put $\delta=1/6$.
For any $\varepsilon\in (0, 1)$, let
$\{y_j\}_{j=j_0}^{\infty}$ be a sequence given by
Lemma \ref{lem5.1}.
\par
We first verify \eqref{(4.1)}.
For $|\xi|<1/6$ and $\lambda\in\Lambda_{y_j}$,  we write
$A_j:=|\hat\mu_{>y_{j+1}}(\xi+\lambda)|$.
Combining \eqref{(5.4)}, $p_n\geq3$, and the bounds on
$a_np_n^{-1}$ and $b_np_n^{-1}$, we obtain
\begin{align}\label{(5.5)}
|{a_n}{P^{-1}_n}(\xi+\lambda)|<2^{-1}\cdot{3^{y_j+1-n}},
\quad |{b_n}{P^{-1}_n}(\xi+\lambda)|\leq 2^{-1}M\sqrt{n}\cdot{3^{y_j+1-n}}
\end{align}
for $n>y_j$ and $j\gtrsim 1$. By Lemma \ref{lem5.1},
$k_j-s\leq y_j+1\leq k_j$,
and hence
\begin{align*}
k_{j+1}-k_j-s\leq y_{j+1}-y_j\leq k_{j+1}-k_j+s.
\end{align*}
Since $k_j=\lfloor x_j\rfloor$, the above estimate
and \eqref{(5.2)} yield
\begin{align}\label{(5.6)}
\frac{y_{j+1}}{9^{y_{j+1}-y_j}}< \frac{k_{j+1}}{9^{k_{j+1}-k_j-s}}\leq 9^{s+1}
\frac{x_{j+1}}{9^{x_{j+1}-x_j}}=9^{s+1}c,
\end{align}
where $c$ is given by \eqref{(5.1)}.
Repeating the argument for \eqref{(4.7)} with
\eqref{(5.5)} and \eqref{(5.6)}, we deduce that
\begin{align*}
A_j\geq \exp\big\{-\frac{9\pi^2}4\sum_{n>y_{j+1}}\frac 1{9^{n-y_j}}-\frac {9\pi^2M^2}4\sum_{n>y_{j+1}}
\frac{n}{9^{n-y_j}}\big\}, \quad j\gtrsim1.
\end{align*}
Evaluating the two series gives
\begin{align}\label{(5.7)}
A_j\geq\exp\big\{-\frac{9\pi^2}{32}
\big(\frac{1+\frac98M^2}{9^{y_{j+1}-y_j}}
+M^2\frac{y_{j+1}}{9^{y_{j+1}-y_j}}\big)
\big\},\quad j\gtrsim1.
\end{align}
By Corollary \ref{cor2.2}, $k_{j+1}-k_j\to\infty$
and hence $y_{j+1}-y_j\to\infty$.
This, together with \eqref{(5.1)}, \eqref{(5.6)}
and \eqref{(5.7)}, implies that
\begin{align}\label{(5.8)}
A_j^2=|\hat\mu_{>y_{j+1}}(\xi+\lambda)|^2
>e^{-\varepsilon},\quad
|\xi|<1/6,\;\lambda\in\Lambda_{y_j},\;j\gtrsim1.
\end{align}
Thus \eqref{(4.1)} holds.
\par
It remains to construct $\{\tau_j\}$ with
$\sum_j\tau_j=\infty$ such that \eqref{(4.2)} holds.  For $|\xi|<1/6$ and
$\lambda\in \Lambda_{y_j}$, write
$$
\hat\mu_{y_j<n\leq y_{j+1}}(\xi+\lambda)
:=\prod_{n=y_j+1}^{y_{j+1}}
\frac13\big(1+e^{2\pi i\frac{a_n}{P_n}(\xi+\lambda)}
+e^{2\pi i\frac{b_n}{P_n}(\xi+\lambda)}\big).
$$
It follows from \eqref{(3.1)}, \eqref{(5.3)}, and the
continuity and periodicity of $t\mapsto e^{2\pi it}$
that the modulus of the first factor is bounded below
by a positive constant $c_1$ independent of $j$, $\xi$
and $\lambda$.
Taking real parts and using \eqref{(5.5)} for the
remaining factors, we obtain
\begin{align*}
|\hat\mu_{y_j<n\leq y_{j+1}}(\xi+\lambda)|
\geq c_2\,3^{-(y_{j+1}-y_j)},
\end{align*}
where $c_2=3c_1\prod_{k=1}^{\infty}\cos(\pi/3^k)$.
Note that $\hat\mu_{>y_{j+1}}=\hat\mu_{y_{j+1}<n\leq y_{j+2}}\hat\mu_{>y_{j+2}}$. The above estimate and \eqref{(5.8)} yield
\begin{align*}
|\hat\mu_{>y_{j+1}}(\xi+\lambda)|^2
\geq c_2^2e^{-\varepsilon}9^{-(y_{j+2}-y_{j+1})}
=:\tau_{j+1},
\end{align*}
for $|\xi|<1/6$, $\lambda\in\Lambda_{y_{j+1}}$
and $j\gtrsim1$. This proves \eqref{(4.2)}.
Since $x_{j+2}-x_{j+1}+s+1\geq y_{j+2}-y_{j+1}$, \eqref{(5.2)} gives
$$
\tau_{j+1}\geq
\frac{c\,c_2^2e^{-\varepsilon}}{9^{s+1}x_{j+2}}.
$$
Hence $\sum_j\tau_j=\infty$ by Corollary \ref{cor2.3}.
 Theorem \ref{thm1.4} follows from Theorem \ref{thmA}.
\end{proof}

\noindent{\bf Declaration of AI use.}
This paper is a companion to \cite{DLWYY}.
The main results presented here were obtained before 2025
without AI assistance. The authors subsequently used ChatGPT (OpenAI) to refine the language of the manuscript.


\begin{thebibliography}{9999}
\bibitem {An-He-He-2019}{L. X. An, L. He, X. G. He}, {Spectrality and non-spectrality of the Riesz product measures
with three elements in digit sets}, J. Funct. Anal. 277 (2019), no. 1, 255-278.

\bibitem {DHL13}{X. R. Dai, X. G. He, C. K. Lai}, {Spectral property of Cantor measures with consecutive digits}, Adv. Math. 242 (2013), 187-208.

\bibitem {Dai_He_Lau}{X. R. Dai, X. G. He, K. S. Lau}, {On spectral N-Bernoulli measures}, Adv. Math. 259 (2014), 511-531.

\bibitem {DLWYY}{X. H. Dong, Z. Y. Lu, X. Y. Yan, M. S. Yang}, {Criteria for spectral measures},  subbmitted.


\bibitem{FDLW}{X. Q. Fu, X. H. Dong,  Z. S. Liu, Z. Y. Wang}, {Spectral property of certain Moran measures
with three-element digit sets}, Fractals 27 (2019), no. 4, 1950068, 9 pp.
\bibitem{JP98}{P. Jorgensen, S. Pedersen}, {Dense analytic subspaces in fractal $L^2$-spaces},
J. Anal. Math. 75 (1998), 185-228.

\bibitem {Liu}{Z. S. Liu}, {The existence and spectrality of Moran measures}, Hunan Normal University, PhD dissertation (2020).

\bibitem{LDZ}{Z. Y. Lu, X. H. Dong, P. F. Zhang}, {Spectrality of some one-dimensional Moran measures}, J. Fourier Anal.
 Appl. 28 (2022), no. 4, Paper No. 63, 22 pp.

\bibitem {Str00}{ R. Strichartz}, {Mock Fourier series and transforms associated with certain Cantor measures},
J. Anal. Math. 81 (2000), 209-238.

\bibitem{WDL}{Z. Y. Wang, X. H. Dong, Z. S. Liu}, {Spectrality of certain Moran measures with three-element digit sets},
J. Math. Anal. Appl. 459 (2018), no. 2,  743-752.

\bibitem{YAL}{X. Y. Yan, W. H. Ai, S. J. Li}, {Spectrality and non-spectrality of a class of Moran measures with three-element digits}, J. Math. Anal. Appl. 566 (2027), no. 1, Paper No. 131035, 17 pp.
\end{thebibliography}
\end{document}